\documentclass{amsart}

\usepackage[T1]{fontenc}
\usepackage{lmodern}
\usepackage{amssymb}
\usepackage{tikz-cd}
\usepackage[shrink=25,step=5]{microtype}
\usepackage[hidelinks]{hyperref}
\hypersetup{
	pdftitle={A polynomial map of affine three-space with transcendental second dynamical degree},
	pdfauthor={Enbo Shao},
	pdflang={en-US}
}

\newtheorem*{mainthm}{Main Theorem}
\newtheorem*{perron}{Conjecture}
\newtheorem{prop}{Proposition}

\newcommand{\A}{\mathbb A}
\newcommand{\PP}{\mathbb P}
\newcommand{\C}{\mathbb C}
\newcommand{\la}{\lambda}
\newcommand{\rat}{\dashrightarrow}

\begin{document}
	
	\title[A transcendental second dynamical degree]
	{A polynomial map of affine three-space with
		transcendental second dynamical degree}
	
	\author{Enbo Shao}
	\address{Liaoning Institute of Science and Technology}
	\email{shaoenbo@lnist.edu.cn}
	
	\begin{abstract}
		We construct a dominant polynomial self-map of complex affine
		three-space whose second dynamical degree is transcendental.
	\end{abstract}
	
	\maketitle
	
	\section{Introduction}
	
	We work over $\C$. Let $T$ be a dominant polynomial self-map of $\A^n$
	or a dominant rational self-map of $\PP^n$. We write $T^k$ for the
	$k$th iterate of $T$. For $0\le p\le n$, choose a general $p$-plane
	$L$ in the source and a general linear subspace $M$ of codimension
	$p$ in the target. In the affine case we use affine linear subspaces.
	The \emph{$p$th degree} $\deg_p(T)$ is the number of points $x\in L$,
	counted with multiplicity, for which $T(x)$ is defined and belongs to
	$M$. The \emph{$p$th dynamical degree} of $T$ is
	\[
	\la_p(T)=\lim_{k\to\infty}\deg_p(T^k)^{1/k}.
	\]
	The limit exists and is invariant under birational conjugacy
	\cite[Theorem~1]{Dan}.
	
	Bell, Diller and Jonsson \cite{BDJ} constructed a dominant rational
	map $f\colon\PP^2\rat\PP^2$ with transcendental first dynamical degree.
	Can a polynomial self-map of affine space also have a transcendental
	dynamical degree?
	
	A real algebraic integer $\alpha\ge1$ is a \emph{weak Perron number}
	if every conjugate has modulus at most $\alpha$. Blanc and van Santen
	\cite[Question~1.1.2]{BvS} asked whether $\la_1(T)$ is a weak Perron
	number of degree at most $n$ for every dominant polynomial self-map
	$T$ of $\A^n$. Bisi, Hauenstein and Truong \cite[Conjecture~1.2]{BHT}
	record a version for all $p$ with no degree bound.
	
	\begin{perron}
		For every dominant polynomial map $T\colon\A^n\to\A^n$, all the
		dynamical degrees $\la_0(T),\ldots,\la_n(T)$ are weak Perron numbers.
	\end{perron}
	
	\subsection*{The first dynamical degree}
	For dominant polynomial maps of $\A^2$ \cite[Theorem~7.7 and \S7.4]{FJ}
	and affine-triangular automorphisms of $\A^3$ \cite[Theorem~1]{BvS},
	$\la_1$ is a weak Perron number of degree at most two.
	Dang and Favre \cite[Theorem~2]{DF} proved the following result for
	$n\ge2$ over any field $K$ of characteristic zero. If
	$T\colon\A^n_K\to\A^n_K$ is a proper polynomial map and
	$\la_1(T)^2>\la_2(T)$, then $\la_1(T)$ is an algebraic number
	of degree at most $n$ over $\mathbb Q$.
	
	\subsection*{Higher dynamical degrees}
	Since $\la_0=1$ and $\la_n=\deg_n(T)$, the first new case is
	$\la_2$ in dimension three. By log-concavity \cite[Theorem~1.1(3)]{Tru},
	we have $\la_p^2\ge\la_{p-1}\la_{p+1}$ for $1\le p<n$.
	When $n=3$, taking $p=1$ and $p=2$ gives
	\[
	\sqrt{\la_1\la_3}\le\la_2\le\la_1^2.
	\]
	For a polynomial automorphism $T$, interchanging $L$ and $M$ gives
	$\la_p(T)=\la_{n-p}(T^{-1})$. In particular, $\la_2(T)=\la_1(T^{-1})$
	on $\A^3$. Dang and Favre \cite[Corollary~3]{DF} used this identity
	and their theorem above to show that all dynamical degrees of a polynomial
	automorphism of $\A^3$ are algebraic numbers of degree at most six.
	
	Bisi, Hauenstein and Truong \cite[Lemma~3.1(3)]{BHT} proposed a
	candidate counterexample on $\A^4$. Our example on $\A^3$ shows that
	$\la_2$ can be transcendental even when $\la_1$ and $\la_3$ are
	integers. 
	
	\begin{mainthm}
		Let $A=X^4Y$, $B=Y^4Z$ and $C=X^2Z^3$. The map $F\colon\A^3\to\A^3$
		given by
		\begin{equation}\label{eq:F}
			F(X,Y,Z)=\bigl(A(A-B-C),\,B(B-A-C),\,C(C-A-B)\bigr)
		\end{equation}
		is dominant. Its second dynamical degree is transcendental, while
		$\la_1(F)=10$ and $\la_3(F)=100$.
	\end{mainthm}
	
	\section{Construction of the polynomial map}
	
	Start with a rational plane map $f$ whose first dynamical degree is
	transcendental. A point $[x]\in\PP^2$ represents the line $\C x$ through
	the origin in $\A^3$. We seek a polynomial map $F$ that sends each
	general line to the line prescribed by $f$, so that
	\[
	[F(x)]=f([x]).
	\]
	If $F$ has degree $d$ along a general line through the origin, then
	$d\,\la_1(f)$ is one of the two terms in the product formula for
	$\la_2(F)$ \cite[Theorem~4]{Dan}. This is how the first dynamical
	degree of $f$ enters the construction.
	
	\subsection*{From the plane map to three polynomials}
	
	Take the map of Bell, Diller and Jonsson \cite{BDJ} with parameters
	$(3,1)$. In the chart $[1:u:v]$, first apply the monomial map
	\[
	h([1:u:v])=[1:u^3v:v^3/u]
	\]
	and then the quadratic birational involution
	\[
	g([R:S:T])=[R(R-S-T):S(S-R-T):T(T-R-S)].
	\]
	Thus $f(x)=g(h(x))$.
	
	Put $u=Y/X$ and $v=Z/X$. The common denominator is $X^4Y$.
	Multiplying all three coordinates by it leaves the projective point unchanged,
	\begin{align*}
		h([X:Y:Z])
		&=\left[1:\frac{Y^3 Z}{X^4}:\frac{Z^3}{X^2Y}\right]\\
		&=[X^4Y:Y^4Z:X^2Z^3].
	\end{align*}
	Write $A=X^4Y$, $B=Y^4Z$ and $C=X^2Z^3$. Applying $g$ gives
	\[
	f([X:Y:Z])=[A(A-B-C):B(B-A-C):C(C-A-B)].
	\]
	The key step is to use the three entries inside the brackets as
	the coordinates of a polynomial map on $\A^3$. This gives
	\[
	F(X,Y,Z)=\bigl(A(A-B-C),\,B(B-A-C),\,C(C-A-B)\bigr).
	\]
	This is the map \eqref{eq:F}. Since $A,B,C$ have degree five and
	$g$ is quadratic, $F$ is homogeneous of degree ten. Thus
	\[
	[F(x)]=f([x]),\qquad F(tx)=t^{10}F(x).
	\]
	
	\subsection*{The dynamical degrees of the plane map}
	
	By \cite{BDJ}, $\la_1(f)$ is transcendental if no positive power of
	$3+i$ is real. If $(3+i)^k$ were real for some $k\ge1$, then
	$(3+i)^k=(3-i)^k$, so $\zeta=(3+i)/(3-i)$ would be a root of unity.
	Its sum with its inverse would be an algebraic integer. But
	$\zeta+\zeta^{-1}=8/5$, and every rational algebraic integer is an
	integer. Thus $\la_1(f)$ is transcendental.
	
	Since $g$ is birational, it suffices to count preimages under $h$
	to compute $\la_2(f)$. For a general point $[1:s:t]$, we have
	\[
	u^3v=s,\quad v^3/u=t
	\quad\Longleftrightarrow\quad
	v=s/u^3,\quad u^{10}=s^3/t.
	\]
	Each of the ten roots for $u$ gives one $v$. The images of the coordinate
	lines miss a general point, so these are all its preimages. Thus $f$
	is dominant and $\la_2(f)=10$.
	
	\subsection*{Homogeneous lifting}
	
	The construction above works in any dimension. The following
	proposition explains how the degree along a line and the dynamical
	degrees of the map on directions combine.
	
	\begin{prop}\label{prop:lift}
		Let $n\ge1$ and let $f=[P_0:\cdots:P_n]\colon\PP^n\rat\PP^n$ be
		a dominant rational map over $\C$, where the $P_i$ are forms of
		degree $d\ge1$. Its \emph{homogeneous lift}
		\[
		F=(P_0,\ldots,P_n)\colon\A^{n+1}\longrightarrow\A^{n+1}
		\]
		is dominant, and
		\begin{equation}\label{eq:lift}
			\la_p(F)=d\,\la_{p-1}(f)\qquad (1\le p\le n+1).
		\end{equation}
	\end{prop}
	
	Here $d$ is the degree of the chosen lift. A common factor of the
	$P_i$ can be cancelled in the projective coordinates of $f$, so
	$\deg(f)$ may be smaller than $d$.
	
	\begin{proof}
		Let $\pi(x)=[x]$ be the projection onto the space of directions.
		The diagram commutes wherever both sides are defined. Homogeneity
		describes the action along each line.
		\[
		\begin{tikzcd}[column sep=large,row sep=large]
			\A^{n+1} \arrow[r,"F"] \arrow[d,dashed,"\pi"'] &
			\A^{n+1} \arrow[d,dashed,"\pi"]\\
			\PP^n \arrow[r,dashed,"f"'] & \PP^n
		\end{tikzcd}
		\qquad\qquad F(tx)=t^dF(x).
		\]
		Every complex number has a $d$th root, so $F$ maps a general line
		$\C x$ onto $\C F(x)$. The image lines have dense union because $f$
		is dominant. Thus $F$ is dominant.
		
		To compute the relative degrees, write a general point as $tv$ with
		$v=(1,u_1,\ldots,u_n)$. The coordinates $([v],t)$ give a birational
		model $\PP^n\times\PP^1$ on which $\pi$ is the first projection.
		For each $k\ge1$, homogeneity gives
		\[
		F^k(tv)=t^{d^k}F^k(v).
		\]
		For general $[v]$, the first coordinate $a_k(v)$ of $F^k(v)$
		is nonzero by dominance. In the chosen coordinates the map from the
		fiber over $[v]$ to the fiber over $f^k([v])$ is therefore
		$t\mapsto a_k(v)t^{d^k}$, of degree $d^k$.
		
		This is precisely the first relative degree of $F^k$.
		Indeed, in the definition \cite{Dan}, $n$ general hyperplanes on
		$\PP^n$ select one source fiber, and a general divisor of bidegree
		$(1,1)$ meets the target fiber in one point. It follows that
		\[
		\la_0(F\mid\pi)=1,\qquad
		\la_1(F\mid\pi)=\lim_{k\to\infty}(d^k)^{1/k}=d.
		\]
		
		Since $\pi(F(x))=f(\pi(x))$, the product formula of Dinh and
		Nguy\^en \cite[Theorem~1.1]{DN} and Dang \cite[Theorem~4]{Dan} applies.
		The fiber has dimension one, so only relative indices $0$ and $1$
		occur. Hence
		\[
		\la_p(F)=
		\begin{cases}
			\max\{\la_p(f),\,d\,\la_{p-1}(f)\}, & 1\le p\le n,\\
			d\,\la_n(f), & p=n+1.
		\end{cases}
		\]
		To compare the two terms, recall that the dynamical degrees of $f$
		are log-concave \cite[Theorem~1.1(3)]{Tru}. Thus
		$\la_i(f)^2\ge\la_{i-1}(f)\la_{i+1}(f)$, so the successive ratios
		are nonincreasing. For $1\le p\le n$ we obtain
		\[
		\frac{\la_p(f)}{\la_{p-1}(f)}
		\le \frac{\la_1(f)}{\la_0(f)}
		=\la_1(f)\le\deg(f)\le d.
		\]
		Here $\la_1(f)\le\deg(f)$ follows from $\deg(f^k)\le(\deg f)^k$.
		Thus $d\,\la_{p-1}(f)$ attains the maximum, proving \eqref{eq:lift}.
	\end{proof}
	
	\section{The three dynamical degrees}\label{sec:degrees}
	
	Proposition~\ref{prop:lift} shows that $F$ is dominant and reduces
	the calculation to the three dynamical degrees of the plane map $f$. We have
	$\la_0(f)=1$, and Section~2 shows that $\la_1(f)$ is transcendental
	and $\la_2(f)=10$. Taking $d=10$ in \eqref{eq:lift} gives
	\[
	\la_1(F)=10\,\la_0(f)=10,\qquad
	\la_2(F)=10\,\la_1(f),\qquad
	\la_3(F)=10\,\la_2(f)=100.
	\]
	Thus $\la_2(F)$ is transcendental. Of course, we can also compute
	the three degrees separately.
	
	\subsection*{The first dynamical degree}
	The leading homogeneous part of $F$ is $F$ itself. It fixes the
	nonzero point $(-1,-1,-1)$, so none of its iterates is identically
	zero. By Blanc and van Santen \cite[Proposition~A(3)]{BvS} with
	$\mu=(1,1,1)$, $F$ is algebraically stable. Hence
	\[
	\deg(F^k)=\deg(F)^k=10^k,\qquad \la_1(F)=10.
	\]
	
	\subsection*{The second dynamical degree}
	For $p=2$, the product formula \cite[Theorem~4]{Dan} used in
	Proposition~\ref{prop:lift} gives
	\[
	\la_2(F)=\max\{\la_2(f),\,10\,\la_1(f)\}.
	\]
	We computed $\la_2(f)=10$ in Section~2. Since every iterate of $f$
	has degree at least one, $\la_1(f)\ge1$. Thus
	\[
	\boxed{\la_2(F)=10\,\la_1(f).}
	\]
	The right-hand side is transcendental by the choice of $f$.
	
	\subsection*{The third dynamical degree}
	Let $y$ be a general point of $\A^3$. Any solution of $F(x)=y$
	must satisfy $f([x])=[y]$. There are ten such directions, as we saw
	in Section~2.
	
	On each of these lines choose a nonzero vector $x$. For general $y$
	we have $F(x)=cy$ for some $c\ne0$. By homogeneity,
	\[
	F(tx)=y \quad\Longleftrightarrow\quad t^{10}=1/c.
	\]
	Each of the ten lines gives ten distinct solutions. The lines meet
	only at the origin, which does not map to $y$. Thus
	\[
	\la_3(F)=\deg_3(F)=10\cdot10=100.
	\]
	This proves the main theorem.\qed
	
	\section*{Acknowledgments}
	
	This paper grew out of my study of dynamical degrees. While searching
	the literature, I came across the product formula \cite{DN,Dan} and
	saw how it could relate the first dynamical degree of a rational plane
	map to the second dynamical degree of a polynomial map in three
	variables. I immediately thought of using the plane map of Bell,
	Diller and Jonsson \cite{BDJ} to construct a counterexample.
	
	The explicit map of degree ten in \eqref{eq:F} was generated 
	by GPT~6.3~Astra. After receiving this example, I worked out a
	proof of the main theorem by computing the three dynamical degrees
	separately. I have retained this argument in Section~\ref{sec:degrees}.
	GPT~6.3~Astra subsequently supplied the full result stated in
	Proposition~\ref{prop:lift} and shortened its proof. It also helped
	me organize and typeset the manuscript and polish the English.


\begin{thebibliography}{BvS}
		
		\bibitem[BDJ]{BDJ}
		J.~P. Bell, J. Diller and M. Jonsson,
		\href{https://arxiv.org/abs/1907.00675}{\emph{A transcendental dynamical degree}},
		Acta Math. \textbf{225} (2020), 193--225.
		
		\bibitem[BHT]{BHT}
		C. Bisi, J.~D. Hauenstein and T.~T. Truong,
		\href{https://arxiv.org/abs/2208.14327}{\emph{Some interesting birational morphisms of smooth affine quadric $3$-folds}},
		Nonlinearity \textbf{37} (2024), 075006.
		
		\bibitem[BvS]{BvS}
		J. Blanc and I. van Santen,
		\href{https://arxiv.org/abs/1912.01324}{\emph{Dynamical degrees of affine-triangular automorphisms of affine spaces}},
		Ergodic Theory Dynam. Systems \textbf{42} (2022), 3551--3592.
		
		\bibitem[Dan]{Dan}
		N.-B. Dang,
		\href{https://arxiv.org/abs/1701.07760}{\emph{Degrees of iterates of rational maps on normal projective varieties}},
		Proc. Lond. Math. Soc. (3) \textbf{121} (2020), 1268--1310.
		
		\bibitem[DF]{DF}
		N.-B. Dang and C. Favre,
		\href{https://arxiv.org/abs/2006.10262}{\emph{Spectral interpretations of dynamical degrees and applications}},
		Ann. of Math. (2) \textbf{194} (2021), 299--359.
		
		\bibitem[DN]{DN}
		T.-C. Dinh and V.-A. Nguy\^en,
		\href{https://arxiv.org/abs/0903.2621}{\emph{Comparison of dynamical degrees for semi-conjugate meromorphic maps}},
		Comment. Math. Helv. \textbf{86} (2011), 817--840.
		
		\bibitem[FJ]{FJ}
		C. Favre and M. Jonsson,
		\href{https://arxiv.org/abs/math/0410417}{\emph{Eigenvaluations}},
		Ann. Sci. \'Ecole Norm. Sup. (4) \textbf{40} (2007), 309--349.
		
		\bibitem[Tru]{Tru}
		T.~T. Truong,
		\href{https://arxiv.org/abs/1605.05049}{\emph{Relative dynamical degrees of correspondences over a field of arbitrary characteristic}},
		J. Reine Angew. Math. \textbf{758} (2020), 139--182.
		
	\end{thebibliography}
\end{document}